\documentclass[11pt]{amsart}
\usepackage{amsmath,amssymb,amsthm}
\usepackage{hyperref}
\usepackage{url}
\expandafter\def\expandafter\UrlBreaks\expandafter{\UrlBreaks\do\_}
\usepackage{array}
\hypersetup{
  pdftitle={Primes between consecutive real powers under the Riemann hypothesis},
  pdfauthor={Balakrishnan Varadarajan},
  pdfsubject={Explicit prime intervals under RH with rigorous interval certification}
}
\newtheorem{theorem}{Theorem}[section]
\newtheorem{proposition}[theorem]{Proposition}
\newtheorem{lemma}[theorem]{Lemma}

\theoremstyle{remark}

\newcommand{\R}{\mathbb R}

\newcommand{\wh}{\widehat}

\newcommand{\Si}{\operatorname{Si}}
\newcommand{\e}{\mathrm e}

\title[Primes between consecutive real powers]{Primes between consecutive real powers under the Riemann hypothesis}
\author{Balakrishnan Varadarajan}
\address{Meta, 1 Hacker Way, Menlo Park, CA 94025, USA}
\email{balakv@meta.com}
\date{November 26, 2026}
\subjclass[2020]{11N05, 11M26, 11Y11, 65G20}
\keywords{primes in short intervals, Riemann hypothesis, Legendre's conjecture, interval arithmetic, prime certificates}

\begin{document}

\begin{abstract}
Assume the Riemann hypothesis.  We prove that, for every real $x\geq 1$ and every
$\alpha\geq 2.2158$, the interval
\[
             [x^\alpha,(x+1)^\alpha]
\]
contains a prime.  To our knowledge, this improves the best previously
established exponent for all real $x\geq1$, namely $2.25$, due to Chamberland
and Straub, and their indicated refinement $2.2253$.  The proof combines the explicit
prime-interval argument of Carneiro, Milinovich, and Soundararajan with the
verification of Oppermann's conjecture by Sorenson and Webster.  A six-term
cosine kernel is certified with 192-bit Arb ball arithmetic.  We also give a
simpler one-term proof for $\alpha\geq2.218$, quantify a limitation of the
present explicit-formula--Brun--Titchmarsh framework, and show, again under RH,
that the exponent $11/5$ for all real $x\geq1$ would follow from an Oppermann
verification through $2.6\cdot10^{15}$.  Finally, we describe an independently
checkable prime-chain certificate for the corresponding direct computation.
\end{abstract}

\maketitle

\section{Introduction}

Legendre's conjecture asserts that there is a prime between $n^2$ and
$(n+1)^2$ for every positive integer $n$.  Chamberland and Straub
\cite{CS} recently considered a real-variable weakening: for which $\alpha>2$
does every interval $[x^\alpha,(x+1)^\alpha]$, with real $x\geq1$, contain a
prime?  Combining an explicit theorem of Carneiro, Milinovich, and
Soundararajan \cite{CMS} with the computation of Sorenson and Webster
\cite{SW}, they proved, under the Riemann hypothesis (RH), that $\alpha\geq
2.25$ suffices.  They observed that a more careful use of the same inputs gives
$\alpha\geq2.2253$.

Unconditionally, Baker, Harman, and Pintz \cite{BHP} imply the corresponding
statement for all sufficiently large $x$ when $\alpha\geq2.106$ (see
\cite[Corollary 1.4]{CS}), but do not give an effective all-$x$ result.  For
all integral $n$, Cully-Hugill and Johnston \cite{CHJ} obtain the
unconditional all-range exponent $90$.  These results are complementary to the
RH-conditional, real-$x$, all-range question studied here.

Our main result is the following.

\begin{theorem}\label{thm:main}
Assume RH.  For every real $x\geq1$ and every $\alpha\geq2.2158$, the interval
\[
                     [x^\alpha,(x+1)^\alpha]
\]
contains a prime.
\end{theorem}

The quantifier over real $x$ is important.  A prime in every interval
$[n^\alpha,(n+1)^\alpha]$ for integral $n$ does not in general imply the same
statement for intervals whose left endpoint moves continuously.  On November
25, 2026, O'Neill \cite{ONeill} announced a preprint of O'Neill, Kirkby,
Astra, and Fable \cite{OKAF}, dated November 24, 2026, which proves that the
open interval $(n^{11/5},(n+1)^{11/5})$ contains a prime for every positive
integer $n$.  Its proof uses RH.
Its analytic part, based on a twelve-mode cosine kernel together with
\cite{MV} and \cite{CMS}, covers every real $x\geq3.5\cdot10^{13}$.  The
remaining integers $n$ are handled by a computation, which also verifies
Legendre's conjecture up to $10^{14}$ and whose certificates are only partly
released.  We have not checked that work and do not use it.  Its main theorem
concerns integral $n$, and for real $x$ its analytic range does not meet the
range $x^{11/10}<7.05\cdot10^{13}$ supplied by the Sorenson--Webster
computation.  Theorem~\ref{thm:main} instead covers every real $x\geq1$, using
only the published Sorenson--Webster range and the interval certificate of
Section~\ref{sec:kernels}.  To our knowledge, no smaller exponent has
previously been established for all real $x\geq1$, even under RH.

The analytic input of \cite{CMS} states that, under RH, every
\[
       [X,X+\tfrac{22}{25}\sqrt X\log X],\qquad X\geq4,
\]
contains a prime.  Instead of discarding all lower-order terms in their
explicit formula, we retain the favorable term
$-\log(c\log X/2)$ and subdivide the Brun--Titchmarsh sum.  The resulting
$X$-dependent constant is about $0.7970$ at the transition point when the original
one-term kernel is used.  An optimized six-term kernel lowers it to about $0.7751$.
The first value already proves the following simpler statement.

\begin{theorem}\label{thm:simple}
Assume RH.  For every real $x\geq1$ and every $\alpha\geq2.218$, the interval
$[x^\alpha,(x+1)^\alpha]$ contains a prime.
\end{theorem}

The numerical part of Theorem~\ref{thm:main} is rigorous.  The kernel
coefficients are exact terminating decimals.  We isolate all zeros of a
rational factor, integrate between consecutive sign changes by an exact
sine-integral antiderivative, bound the tail analytically, and perform all
remaining operations with 192-bit Arb balls.  In particular, no conclusion is
based on double-precision quadrature or on an assumed rounding error.

Section~\ref{sec:inputs} records the published inputs.  In
Section~\ref{sec:criterion} we derive the explicit short-interval criterion,
including the lower-order terms and all error bounds.  Sections
\ref{sec:kernels} and \ref{sec:proofmain} give the certificate and prove the
theorems.  Section~\ref{sec:barrier} quantifies a limitation of this framework.
Section~\ref{sec:further} explains what further computation would prove
$\alpha=11/5$ for all real $x\geq1$ and gives a verifiable prime-chain
construction.  No such large-scale computation is claimed here.

\section{Published inputs}\label{sec:inputs}

We use the following results exactly in the ranges shown.

\begin{center}
\begin{tabular}{>{\raggedright\arraybackslash}p{0.25\textwidth}
                >{\raggedright\arraybackslash}p{0.63\textwidth}}
\hline
Input & Statement used \\
\hline
Carneiro--Milinovich--Soundararajan \cite[Theorem 5]{CMS}
& Assuming RH, $[X,X+(22/25)\sqrt X\log X]$ contains a prime for every $X\geq4$.\\[2mm]
Their zero-counting lemma \cite[Lemma 9]{CMS}, derived there from
\cite[Corollary 1]{Trudgian}
& For $t\geq\e$,
$\left|N(t)-\frac{t}{2\pi}\log\frac{t}{2\pi\e}-\frac78\right|
\leq0.15\log t+3$.\\[2mm]
Montgomery--Vaughan \cite{MV}
& For all $X,Y>1$,
$\pi(X+Y)-\pi(X)<2Y/\log Y$.\\[2mm]
Sorenson--Webster \cite{SW}
& Oppermann's two intervals $[n^2,n(n+1)]$ and
$[n(n+1),(n+1)^2]$ each contain a prime for every integer
$1\leq n\leq N_0$, where $N_0=7.05\cdot10^{13}$.\\[2mm]
Chamberland--Straub \cite[Proposition 3.4]{CS}
& The preceding computation implies that
$[x^\alpha,(x+1)^\alpha]$ contains a prime for real $x\geq1$ and
$\alpha\geq2$ whenever $x^{\alpha/2}<N_0$.\\
\hline
\end{tabular}
\end{center}

The last implication can also be seen directly.  Put $y=x^{\alpha/2}$, so that
$1\leq y<N_0$ and $[y^2,(y+1)^2]\subseteq[x^\alpha,(x+1)^\alpha]$, and let
$m=\lfloor y\rfloor\leq N_0-1$.  If $y^2\leq m(m+1)$, the verified interval
$[m(m+1),(m+1)^2]$ lies inside $[y^2,(y+1)^2]$.  Otherwise
$(y+1)^2>m(m+1)+2m+1=(m+1)(m+2)-1$, so
$[(m+1)^2,(m+1)(m+2)-1]\subseteq[y^2,(y+1)^2]$; this interval contains the
prime supplied by the verified interval $[(m+1)^2,(m+1)(m+2)]$, because
$(m+1)(m+2)$ is even and greater than $2$.  The strict inequality $y<N_0$ is
used here; the endpoint $y=N_0$ will be covered by the analytic argument.

\section{An explicit short-interval criterion}\label{sec:criterion}

We use the Fourier transform
\[
              \wh F(t)=\int_{\R}F(u)\e^{-2\pi iut}\,du.
\]
Fix $1<T\leq1.3$ and real numbers $b_0,\ldots,b_M$.  Set
\[
 \omega_m=\frac{(2m+1)\pi}{2T},\qquad
 \wh F(t)=\begin{cases}
 \displaystyle\sum_{m=0}^M b_m\cos(\omega_mt),& |t|\leq T,\\
 0,&|t|>T.
 \end{cases}                                                     \tag{3.1}
\]
Since $\cos(\omega_mT)=0$, the function $\wh F$ is continuous at its
endpoints.  Fourier inversion gives
\begin{align}
 F(u)&=\sum_{m=0}^M b_m\left
 \{\frac{\sin((\omega_m+2\pi u)T)}{\omega_m+2\pi u}
 +\frac{\sin((\omega_m-2\pi u)T)}{\omega_m-2\pi u}\right\},       \tag{3.2}\\
 F(0)&=\sum_{m=0}^M(-1)^m\frac{2b_m}{\omega_m}.                    \tag{3.3}
\end{align}
The apparent singularities in (3.2) are removable.

Suppose throughout this section that $F(0)>0$, that $\wh F$ is nonincreasing
on $[1,T]$, and hence that it is nonnegative there.  Put
\begin{align}
 I_+&=\int_{|t|>1}\wh F(t)\,dt
 =2\sum_{m=0}^M b_m\frac{\sin(\omega_mT)-\sin\omega_m}{\omega_m},  \tag{3.4}\\
 B&=\sum_{m=0}^M|b_m|,\qquad
 U\geq\|F\|_1,\qquad
 U_Z\geq\|\log^+|u|\,F(u)\|_1.                                  \tag{3.5}
\end{align}
For the two kernels used below we also have
\[
 \|F'\|_1<100,\qquad \|\log^+|u|F'(u)\|_1<50,
 \qquad B<1.23.                                                    \tag{3.6}
\]
These deliberately loose bounds follow directly from (3.2).  For example,
on $|u|\leq3$ one uses
$|F'(u)|\leq2\pi T^2B$.  Beyond $3$, write
\[
 F(u)=\cos(2\pi Tu)\sum_m
       \frac{2(-1)^mb_m\omega_m}{\omega_m^2-4\pi^2u^2}             \tag{3.7}
\]
and integrate the resulting $u^{-2}$ and $u^{-3}$ majorants.  This gives,
for the six-term kernel, the sharper numerical bounds $77.77$ and $35.99$ in
(3.6); the one-term values are smaller.

\begin{proposition}[explicit criterion]\label{prop:criterion}
Assume RH.  Let $L=\log X\geq63.75$, let $0.75\leq c\leq22/25$, and let
$16\leq k\leq24$.  Define
\[
                      s=1-\frac{2\log k}{L-10^{-6}}.
\]
For either kernel in Section~\ref{sec:kernels}, the interval
$[X,X+c\sqrt X\log X]$ contains a prime if
\begin{align}
&\frac{cL}{2}(1-10^{-12})
 \left(F(0)(1-10^{-12})-\frac{4(1+10^{-9})I_+}{s}\right)            \notag\\
&\quad>
 U\left(\frac L2+\log2-\log(cL)+10^{-11}\right)
 +U_Z+\frac{8\wh F(1)}{ks}+10^{-6}(1+B).                            \tag{3.8}
\end{align}
\end{proposition}

\begin{proof}
Suppose that $[X,X+c\sqrt X L]$ has no prime.  Set
\[
 \eta=\frac{cL}{\sqrt X},\qquad
 4\pi\Delta=\log(1+\eta),\qquad
 a=X\e^{2\pi\Delta}=X\sqrt{1+\eta}.
                                                                    \tag{3.9}
\]
Thus the allegedly prime-free interval is
$[a\e^{-2\pi\Delta},a\e^{2\pi\Delta}]$.  Put
\[
 \delta=2\pi\Delta T,
 \qquad \vartheta_m=\frac{(2m+1)\pi}{2\delta}.
\]
Then $\vartheta_m\delta\equiv\pi/2\pmod\pi$ and
$2\pi\Delta\vartheta_m=\omega_m$.

We first record the explicit-formula identity.  Applying the contour argument
of \cite[Lemma 7 and Remark 8]{CMS} to each $\vartheta_m$, multiplying by
$b_m$, and summing gives
\begin{align}
&\sum_{|\log(n/a)|\leq\delta}\frac{\Lambda(n)}{\sqrt n}
       \wh F\left(\frac{\log(n/a)}{2\pi\Delta}\right)              \notag\\
&=\sum_m(-1)^mb_m
 \frac{2\vartheta_m\sqrt a\cosh(\delta/2)}{\tfrac14+\vartheta_m^2}
 -2\pi\sum_\gamma a^{i\gamma}\Delta F(\Delta\gamma)-E_{\rm tr}. \tag{3.10}
\end{align}
Here $\gamma$ runs over ordinates of nontrivial zeros, with multiplicity.  If a
$\vartheta_m$ equals an ordinate, (3.10) is interpreted by continuity; the
singularity is removable.  Moreover,
\[
 |E_{\rm tr}|\leq3B\max_m\vartheta_m^{-1}
                         (\e^\delta/a)^{5/2}.                       \tag{3.11}
\]
For $L\geq63.75$ we have $\eta<8.1\cdot10^{-13}$,
$\Delta<6.5\cdot10^{-14}$, and $\delta<5.3\cdot10^{-13}$.  If $\mathcal M$
denotes the main term in (3.10), direct division by its limiting value gives
\[
 \frac{|\mathcal M-2\pi\Delta\sqrt aF(0)|}{2\pi\Delta\sqrt a}
 \leq\frac{4T}{\pi}\sum_m\frac{|b_m|}{2m+1}
 \left(\frac{\delta^2\e^{\delta/2}}8
       +\frac{\delta^2}{(2m+1)^2\pi^2}\right)<10^{-24}.            \tag{3.11a}
\]
This absolute estimate remains valid for signed coefficients; it does not
replace the sum of errors by a relative error after cancellation.
Consequently, RH and (3.11) give
\begin{align}
2\pi\Delta\sqrt aF(0)(1-10^{-12})
 \leq 2\pi\sum_\gamma|\Delta F(\Delta\gamma)|
 +\sum_n\frac{\Lambda(n)}{\sqrt n}\wh F(t_n)+10^{-20},             \tag{3.12}
\end{align}
where $t_n=\log(n/a)/(2\pi\Delta)$.

For the zeros, summation by parts with the zero-counting estimate in
Section~\ref{sec:inputs} yields
\begin{align}
2\pi\sum_\gamma|\Delta F(\Delta\gamma)|
&\leq \log\frac1{2\pi\Delta}\,\|F\|_1
 +\|\log^+|v|F(v)\|_1+E_Z,                                        \tag{3.13}\\
E_Z&\leq4\pi\Delta\left\{0.15\|\log^+|v|F'(v)\|_1\right.\notag\\
&\hspace{42mm}\left.+(0.15\log(1/\Delta)+3)\|F'\|_1\right\}.\notag
\end{align}
By (3.6), $E_Z<7\cdot10^{-10}$ throughout the stated range.

There are no primes with $|t_p|\leq1$.  Every point in the two side
supports has logarithm at least $L-10^{-6}$.  On the positive side, cover
$(a\e^{2\pi\Delta},a\e^{2\pi\Delta T}]$ by cells beginning at $X_j$ and of
length $\sqrt{X_j}/k$.  The functions $\log v/\sqrt v$ and $\wh F(t(v))$ are
decreasing.  Montgomery--Vaughan therefore gives for each cell
\[
 \sum_{p\ \text{ in the cell}}\frac{\log p}{\sqrt p}\wh F(t_p)
 \leq\frac{4}{ks_j}\wh F(t(X_j)),
 \quad s_j=1-\frac{2\log k}{\log X_j}\geq s.                       \tag{3.14}
\]
Comparing the resulting upper Riemann sum with the integral, retaining the
first-cell boundary term, gives
\[
 \sum_{1<t_p\leq T}\frac{\log p}{\sqrt p}\wh F(t_p)
 \leq\frac4s\left\{\frac{\wh F(1)}k
 +(1+10^{-9})2\pi\Delta\sqrt a\int_1^T\wh F(t)\,dt\right\}.         \tag{3.15}
\]
The negative side is treated in the same way, with the cells taken from $X$
downwards.  The last of these cells may extend at most $\sqrt X/k$ below the
support, so every cell still begins at a point whose logarithm exceeds
$L-10^{-12}$, and $s_j\geq s$ persists.  Thus the two sides together are at most
\[
 \frac{8\wh F(1)}{ks}
 +\frac{4(1+10^{-9})}{s}
       2\pi\Delta\sqrt a\,I_+.                                    \tag{3.16}
\]
The factors hidden by $1+10^{-9}$ are exponentials of at most
$2\pi\Delta T$ and are in fact within $10^{-12}$ of $1$.

It remains to bound prime powers.  The support of (3.10) lies in
$[a\e^{-\delta},a\e^\delta]\subset[X/2,2X]$.  For each exponent $r\geq2$,
the number of possible integer bases is at most
\[
 1+2a^{1/r}\sinh(\delta/r)\leq1+\delta\e^\delta\sqrt a<1+0.6L,
\]
since $\delta\sqrt a\leq\frac T2\,\eta\sqrt X(1+\eta)^{1/4}<0.573L$.
There are at most $\log(2X)/\log2$ exponents, and each summand is bounded by
$B\log(2X)/(2\sqrt{X/2})$.  The resulting bound is less than
$5\cdot10^{-9}B$ at $L=63.75$ and decreases thereafter.  Together with
(3.11) and (3.13), it is absorbed by the final term in (3.8).

Finally,
\[
 2\pi\Delta\sqrt a\geq\frac{cL}{2}(1-10^{-12}),\qquad
 \log\frac1{2\pi\Delta}
 \leq\frac L2+\log2-\log(cL)+10^{-11}.                             \tag{3.17}
\]
Substituting (3.13), (3.16), and (3.17) into (3.12) gives the negation of
(3.8), a contradiction.
\end{proof}

\section{The two kernels and their certification}\label{sec:kernels}

\subsection{A one-term kernel}
Let $\lambda=9/10$, $T=1/\lambda$, and
\[
 \wh F(t)=\frac{\lambda\pi}{4}
           \cos\left(\frac{\pi\lambda t}{2}\right)\mathbf1_{[-T,T]}(t).
                                                                    \tag{4.1}
\]
This is the dilation used in \cite[Section 6]{CMS}.  With
$H(v)=\cos(2\pi v)/(1-16v^2)$, we have $F(v)=H(v/\lambda)$ and
\begin{align}
F(0)&=1,\notag\\
U&=\frac{\lambda}{2}\Si(\pi)<0.833371674,\notag\\
I_+&=1-\sin(9\pi/20)<0.012311660,\notag\\
\wh F(1)&=\frac{9\pi}{40}\cos(9\pi/20)<0.110577008,\notag\\
U_Z&=\frac{\lambda^2}{8(1-\lambda^2/16)}<0.106649112.              \tag{4.2}
\end{align}
The bound for $U$ is the identity $\|F\|_1=\lambda\|H\|_1=\frac{\lambda}{2}\Si(\pi)$:
the value $\|H\|_1=\frac12\Si(\pi)$ is recorded in \cite[remark after
Theorem 1]{CMS}, and it also follows by integrating (4.8) below (with the single
coefficient $b_0=\lambda\pi/4$ and $T=1/\lambda$) between the consecutive sign
changes $v=(2j+1)\lambda/4$, $j\geq1$, of $F$, where the sum telescopes.  The last line follows from $|\cos(2\pi v/\lambda)|\leq1$ and
$\int_1^\infty\log v/v^2\,dv=1$.  Arb evaluation at 192 bits encloses all
quantities in (4.2).  We use $k=24$.

\subsection{The optimized six-term kernel}
For Theorem~\ref{thm:main} we take the exact decimal data
\begin{align}
T&=1.2857192,\notag\\
(b_0,\ldots,b_5)&=(1,
0.1197159,-0.0629801,0.0281714,-0.0106026,0.0028802)                \tag{4.3}
\end{align}
and $k=16$.  The certified enclosures are
\begin{align}
F(0)&\in[1.5421370099544714712,1.5421370099544714714],\notag\\
I_+&\in[0.0256132956318237861,0.0256132956318237863],\notag\\
\wh F(1)&\in[0.1600680411974230532,0.1600680411974230534],\notag\\
B&=1.2243502,\notag\\
\|F\|_1&<1.228548,\qquad
\|\log^+|v|F(v)\|_1<0.018972.                                    \tag{4.4}
\end{align}
On a partition of $[1,T]$ into $20{,}000$ equal cells, interval evaluation
gives
\[
               \wh F'(t)<-0.0020114469\quad(1\leq t\leq T),       \tag{4.5}
\]
so the monotonicity required in Proposition~\ref{prop:criterion} is strict.

We now explain the norm certificate in a reproducible form.  Formula (3.2)
simplifies to
\[
 F(v)=\frac{4T}{\pi}\cos(2\pi Tv)
       \sum_{m=0}^5\frac{(-1)^mb_m(2m+1)}{(2m+1)^2-(4Tv)^2}.        \tag{4.6}
\]
The numerator of the rational factor in the variable $z=(4Tv)^2$, after
multiplication by $625000$, is
\begin{align}
P(z)={}&63620300579220-8648763249069z+328954998420z^2\notag\\
&-4512203382z^3+19875840z^4-1029z^5.                              \tag{4.7}
\end{align}
Arb isolates its five roots, all positive and simple, in balls centered at
\begin{align*}
&11.9299896968884876580,\quad34.8371333491099781408,\\
&68.7809682635981863595,\quad113.3172440952757149481,\\
&19086.8197957904629098615.
\end{align*}
There are no other zeros of the rational factor.  Together with the zeros of
$\cos(2\pi Tv)$, these points partition the positive line into intervals on
which $F$ has constant sign.

An antiderivative, evaluated by Arb's rigorous sine integral, is
\[
 A(v)=\frac1{2\pi}\sum_{m=0}^5b_m
 \left[\Si((\omega_m+2\pi v)T)-\Si((\omega_m-2\pi v)T)\right].     \tag{4.8}
\]
Thus the integral of $|F|$ on every sign interval $[r,r']$ is exactly
$|A(r')-A(r)|$.  We partition $[0,2000]$ at all sign changes (a total of
$5150$ endpoints).  For the logarithmically weighted norm, each sign interval
below $6$ is further divided into pieces of width at most $10^{-3}$, and each
one above $6$ into $16$ equal pieces; on each piece $[r,r']$ with $r'\geq1$ we use
\[
                \int_r^{r'}\log^+v\,|F(v)|\,dv
                \leq\log(r')\,|A(r')-A(r)|.                            \tag{4.9}
\]
Finally, for $v\geq2000$ formula (4.6) gives
\[
 |F(v)|\leq\frac K{v^2},\qquad
 K<0.123684824.                                                     \tag{4.10}
\]
The two tails are bounded by $2K/2000$ and
$2K(\log2000+1)/2000$.  At 192-bit precision the resulting upper-bound balls
are
\[
 1.228547288130497\quad\hbox{and}\quad0.018971163747376,
\]
which are rounded outward to the rational bounds in (4.4).  The certificate
uses Python 3.12 and python-flint 0.9.0; all displayed decimal inputs are parsed
as exact rationals before conversion to Arb balls (see the code availability
statement at the end of the paper).

\section{Proof of the main theorems}\label{sec:proofmain}

For $\alpha>2$ and $Y>1$ define
\[
 c_\alpha(Y)=\frac{\alpha Y^{1/2-1/\alpha}}{\log Y}.                \tag{5.1}
\]
Then
\[
 c_\alpha(Y)\sqrt Y\log Y=\alpha Y^{1-1/\alpha}
 \leq (Y^{1/\alpha}+1)^\alpha-Y.                                  \tag{5.2}
\]
Moreover, $c_\alpha(\e^L)$ is increasing once
$L>2\alpha/(\alpha-2)$, a condition amply satisfied below.

\begin{lemma}[cell verification]\label{lem:cells}
For the one-term kernel, inequality (3.8) holds with
$c=c_{2.218}(\e^L)$ for every
\[
 2\log(7.00\cdot10^{13})\leq L
 \quad\hbox{until}\quad c_{2.218}(\e^L)\geq22/25.
\]
For the six-term kernel it holds with $c=c_{2.2158}(\e^L)$ for every
\[
 2\log N_0\leq L
 \quad\hbox{until}\quad c_{2.2158}(\e^L)\geq22/25.
\]
The respective minimum certified margins in (3.8) are greater than
$0.03795$ and $0.01389$.
\end{lemma}

\begin{proof}
Divide the stated $L$-ranges into cells of width $0.01$.  On a cell
$[L_j,L_j+0.01]$, the left side of (3.8) increases with both $c$ and $L$.
For an upper bound on the right side, evaluate its $U L/2$ term at the right
endpoint and its decreasing terms $-U\log(cL)$ and $8\wh F(1)/(ks)$ at the
left endpoint.  Directed Arb evaluation at 192 bits then proves positivity in
all $288$ one-term cells and all $378$ six-term cells.  At the left endpoint
of the last listed cell $c_\alpha(\e^L)<22/25$, and the value $22/25$ is
attained inside that cell; from that point on \cite[Theorem 5]{CMS}
takes over.  The minimum margins are at the first cells.  The exact initial
logarithms are enclosed before the cell additions; no binary floating-point
endpoint is used.
\end{proof}

\begin{proof}[Proof of Theorem~\ref{thm:main}]
It suffices first to take $\alpha=2.2158$.  Put $Y=x^\alpha$.  If $Y<N_0^2$,
then $x^{\alpha/2}<N_0$, and the Sorenson--Webster computation, via the
real-variable reduction in Section~\ref{sec:inputs}, supplies a prime in the
required interval.  If $Y\geq N_0^2$, apply Lemma~\ref{lem:cells},
Proposition~\ref{prop:criterion}, and (5.2) until
$c_\alpha(Y)=22/25$; thereafter apply \cite[Theorem 5]{CMS}.  The analytic
range includes $Y=N_0^2$, so there is no transition gap.

Finally suppose $\alpha>\beta=2.2158$.  Set $z=x^{\alpha/\beta}$.  Then
$z^\beta=x^\alpha$ and
\[
 z+1=x^{\alpha/\beta}+1\leq(x+1)^{\alpha/\beta},
\]
whence $(z+1)^\beta\leq(x+1)^\alpha$.  The interval for exponent $\beta$ is
therefore contained in the interval for exponent $\alpha$.
\end{proof}

The proof of Theorem~\ref{thm:simple} is identical, using the one-term part of
Lemma~\ref{lem:cells}.  We deliberately start at $7.00\cdot10^{13}$, below the
published computational endpoint, to leave a numerical overlap.

\section{A limitation of the present framework}\label{sec:barrier}

We make precise a limitation of the method, not of RH itself.  Consider
kernels of the form (3.1) with $1<T\leq2$, nonnegative and nonincreasing on
$[1,T]$, and estimate side primes solely by the explicit
Montgomery--Vaughan inequality as in Proposition~\ref{prop:criterion}.  Let
$L_0=2\log N_0$.

Carneiro--Milinovich--Soundararajan define the extremal constant
\[
 C^+(A)=\sup_F\frac{F(0)-A\int_{[-1,1]^c}(\wh F(t))_+\,dt}{\|F\|_1},
\]
the supremum being over all even, continuous, real-valued $F\in L^1(\R)$ with
$F\neq0$ (this class contains the kernels above), and prove
\cite[Theorem 2(c.2)]{CMS}
\[
 C^+(A)\leq\min\left\{
 \frac{1.2}{1-0.222/(A-1)},2\right\},\qquad A>1.222.               \tag{6.1}
\]

\begin{proposition}[framework barrier]\label{prop:barrier}
At the present transition $N_0$, no proof through the preceding restricted
criterion can reach $\alpha<2.20703$.  Even a hypothetical kernel attaining
the universal bound $C^+(A)\leq2$ in (6.1) could not reach $\alpha<2.17727$.
\end{proposition}

\begin{proof}
Suppose that $c<0.68904$.  At $L_0$ and
$T\leq2$, either side of the Fourier support has length less than
$26\sqrt X$.  First let $k\geq1/26$.  Then the coefficient of $I_+$ is
\[
 A=\frac4s\geq A_0:=\frac{4(L_0-10^{-6})}{L_0-10^{-6}+2\log26}
   =3.6291795\ldots,                                              \tag{6.2}
\]
with equality at $k=1/26$.  Dropping every positive error and boundary term from (3.8), a necessary
condition is
\[
 \frac{cL_0}{2}C^+(A)>
 \frac{L_0}{2}+\log2-\log(cL_0).                                  \tag{6.3}
\]
If instead $k<1/26$, the subdivision cell is longer than the whole side.
Then $ks<\frac1{26}\bigl(1+2\log26/(L_0-10^{-6})\bigr)$, so the boundary term in (3.8) satisfies
$8\wh F(1)/(ks)\geq188\,\wh F(1)$, whereas
$\frac{cL_0}{2}(A_0-A)I_+\leq4cL_0\wh F(1)\leq176\,\wh F(1)$ because
$0<A_0-A<4$ and $I_+\leq2(T-1)\wh F(1)\leq2\wh F(1)$.  Hence (3.8) with such
a $k$ again implies (6.3) with $A$ replaced by $A_0$.  Since $C^+$ is
nonincreasing, in either case (6.3) holds with $C^+(A_0)$ in place of
$C^+(A)$.  The right side of (6.1) is decreasing here and gives
$C^+(A_0)\leq1.31066894$.  The equality case of (6.3) is then
$c=0.68903948\ldots$.  Through (5.1), this is
$\alpha=2.20703815\ldots$, proving the first assertion.  If instead one grants
only the universal bound $C^+(A)\leq2$, the equality in (6.3) is
$c=0.45795719\ldots$, corresponding to
$\alpha=2.17727874\ldots$.
\end{proof}

The proposition explains why kernel optimization alone gives diminishing
returns.  It does not exclude a sharper explicit sieve, a different explicit
formula, pair-correlation input, or a larger finite computation.

\section{What further computation would give}\label{sec:further}

\subsection{An Oppermann extension}
The following statement is a reduction, not a claim that the indicated
computation has been performed.

\begin{proposition}\label{prop:oppext}
Assume RH.  If Oppermann's conjecture is verified for every integer
$n\leq2.6\cdot10^{15}$, then every interval
$[x^{11/5},(x+1)^{11/5}]$, real $x\geq1$, contains a prime.
\end{proposition}

\begin{proof}
Use the real-variable reduction below
$N_1^2$, where $N_1=2.6\cdot10^{15}$.  Above $N_1^2$, use the six-term kernel
with $\alpha=11/5$.  The same Arb cell procedure starts at
\[
 2\log N_1=70.98857567987624\ldots
\]
and verifies $377$ cells, with minimum margin greater than $0.0267$, before
the $22/25$ theorem takes over.
\end{proof}

If the analytic argument of \cite{OKAF} for real $x\geq3.5\cdot10^{13}$ at
exponent $11/5$ is correct, the same reduction would need Oppermann's
conjecture only up to about $(3.5\cdot10^{13})^{11/10}\approx7.9\cdot10^{14}$;
Proposition~\ref{prop:oppext} uses only the six-term kernel of this paper.

This Oppermann route would require two prime witnesses for each $n$, about
$5.2\cdot10^{15}$ in total.  A direct computation needs much less because it
certifies only the longer $11/5$ intervals; a computation of this direct kind,
for integral $n<3.5\cdot10^{13}$, is reported in \cite{OKAF}.  Starting from
the published range, a direct computation would have to bridge
\[
 N_0^2=4.97025\cdot10^{27}
 \quad\hbox{to}\quad
 N_1^2=6.76\cdot10^{30}.                                          \tag{7.1}
\]
The natural witness count is approximately
\[
 (N_1^2)^{5/11}-(N_0^2)^{5/11}
       =9.93\cdot10^{13}.                                         \tag{7.2}
\]

\subsection{A certified prime chain}
The direct computation can be made independently checkable with the following
integer-only criterion.

\begin{proposition}[chain criterion]\label{prop:chain}
Let $\alpha=p/q>2$ be rational and let $Y_0<Y_1$.  Suppose that
$r_0<r_1<\cdots<r_J$ are proved primes, $r_0\leq Y_0$, $r_J\geq Y_1$, and
\[
 r_{i+1}-r_i\leq
 \ell_i:=\left\lfloor\frac pq
       \left\lfloor r_i^{(p-q)/p}\right\rfloor\right\rfloor.       \tag{7.3}
\]
Then every interval $[x^\alpha,(x+1)^\alpha]$ with
$x^\alpha\in[Y_0,Y_1]$ contains one of the $r_i$.
\end{proposition}

\begin{proof}
If $Y=x^\alpha\geq r_J$, then $Y=Y_1=r_J$ lies in the interval.  Otherwise
let $Y=x^\alpha\in[r_i,r_{i+1})$ with $0\leq i<J$.  Convexity gives
\[
 (x+1)^\alpha\geq Y+\alpha Y^{1-1/\alpha}
 \geq r_i+\alpha r_i^{1-1/\alpha}
 \geq r_i+\ell_i\geq r_{i+1}>Y.
\]
The integer root in (7.3) can be computed exactly.
\end{proof}

For completeness, we describe a short primality certificate suitable for each
$r_i$.  Choose a proved odd prime $R$ with
$R^3\geq2Y_1$ and seek candidates $n\equiv1\pmod R$ with $R^2<n<2Y_1$.
The primality of $R$ itself may be certified by trial division through
$\sqrt R$, by Pocklington, or by any independently checkable standard
certificate.  Find a base $a$ such that
\[
 a^{n-1}\equiv1\pmod n,
 \qquad
 \gcd(a^{(n-1)/R}-1,n)=1.                                        \tag{7.4}
\]
Then every prime divisor of $n$ is $1\pmod R$.  Write uniquely
\[
                  n=c_2R^2+c_1R+1,
                  \qquad0\leq c_1<R.                             \tag{7.5}
\]
The integer $n$ is prime if and only if
\[
                         c_1^2-4c_2                               \tag{7.6}
\]
is not a square.  Indeed, if $n$ is composite, $n=(uR+1)(vR+1)$ because
$R^3\geq n$.  Since $R$ and the prime factors are odd, $u,v$ are positive
even integers; $uv<R$ (as $uvR^2<n<R^3$) implies $u+v\leq uv<R$.  Hence $c_1=u+v$, $c_2=uv$, and
(7.6) equals $(u-v)^2$.  Conversely, a square discriminant in (7.6) factors
$n$ by the quadratic formula.  This is the specialized
\mbox{Brillhart--Lehmer--Selfridge}/Pocklington step used in computational prime
proving; see
\cite[Chapter 4]{CP}.

Thus a verifier needs only exact integer roots, modular exponentiation, gcd,
and an integer square test.  Each listed prime is checked independently; the
ordered list and (7.3) then prove coverage.  The intervals for consecutive
integral $x$ are disjoint apart from endpoints, and those common endpoints are
composite whenever integral.  Therefore any certificate that explicitly
supplies a prime witness for each such interval needs at least
$Y_1^{1/\alpha}-Y_0^{1/\alpha}+O(1)$ distinct witnesses.  This is a lower
bound for explicit witness chains, not for arbitrary mathematical proofs.

No run bridging (7.1) was started for this work.  The point of the section is
that such a future computation can produce a compact, locally verifiable
logical object and that its required witness count is comparable with existing
large prime computations such as \cite{OeSHP}.

\section*{Code availability}
The certification scripts are available from the author on request.  They
require Python~3.12 and python-flint~0.9.0; the command
\texttt{bash run\_all.sh} reruns every check in under a minute and exits with a
nonzero status if any stated inequality is not proved.  The bundle contains:
\begin{itemize}
\item \texttt{README.md}: instructions and the expected output;
\item \texttt{common.py}: the exact inputs (4.3), the formulas (3.3), (3.4),
(4.6), (4.8), and the constants entering (3.8);
\item \texttt{cert\_kernels.py}: (4.2), (4.4)--(4.10), and the bounds (3.6);
\item \texttt{cert\_cells.py}: Lemma~\ref{lem:cells} and
Proposition~\ref{prop:oppext}, writing the cell lists, with a rigorous lower
bound for the margin in (3.8) on every cell, to
\path{cells_one_term_alpha_2.218.csv},
\path{cells_six_term_alpha_2.2158.csv}, and
\path{cells_six_term_alpha_11over5.csv};
\item \texttt{cert\_misc.py}: the numerical constants in
Sections~\ref{sec:criterion}, \ref{sec:barrier}, and \ref{sec:further};
\item \texttt{run\_all.sh} and \texttt{output.txt}: the driver script and
the transcript of a complete run.
\end{itemize}

\section*{Use of AI tools}
AI research agents running on Meta's internal agent infrastructure, built on Anthropic's Claude, OpenAI's GPT and Google's Gemini models, were used extensively in preparing this paper: they developed and
refereed the arguments, carried out the interval computations, searched and
checked the literature, and drafted the text.  The author takes full
responsibility for the content.

\end{document}